\documentclass[reqno]{amsart}

\usepackage{amsmath,amssymb,amsthm,amsfonts,enumerate, enumitem}
\usepackage[hypertexnames=false,colorlinks=true,linkcolor=blue,citecolor=blue,urlcolor=blue]{hyperref}
\usepackage{cleveref}

\usepackage{dsfont}
\usepackage[all]{xy}
\usepackage[T1]{fontenc}
\usepackage{tikz}

\DeclareMathOperator{\Aut}{Aut}

\DeclareMathOperator{\Der}{Der}

\DeclareMathOperator{\Span}{Span}
\DeclareMathOperator{\Max}{Max}
\DeclareMathOperator{\Min}{Min}

\theoremstyle{plain}

\newtheorem{thrm}{Theorem}[section]

\newtheorem{cor}[thrm]{Corollary}
\AtBeginEnvironment{cor}{\crefalias{thrm}{cor}}

\newtheorem{prop}[thrm]{Proposition}
\AtBeginEnvironment{prop}{\crefalias{thrm}{prop}}

\newtheorem{lem}[thrm]{Lemma}
\AtBeginEnvironment{lem}{\crefalias{thrm}{lem}}

\AtBeginEnvironment{conj}{\crefalias{thrm}{conj}}

\AtBeginEnvironment{quest}{\crefalias{thrm}{quest}}

\theoremstyle{definition}
\newtheorem{defn}[thrm]{Definition}
\AtBeginEnvironment{defn}{\crefalias{thrm}{defn}}

\newtheorem{rem}[thrm]{Remark}
\AtBeginEnvironment{rem}{\crefalias{thrm}{rem}}

\AtBeginEnvironment{exm}{\crefalias{thrm}{exm}}

\crefrangeformat{equation}{#3(#1)#4--#5(#2)#6}

\crefname{thrm}{Theorem}{Theorems}
\crefname{lem}{Lemma}{Lemmas}
\crefname{cor}{Corollary}{Corollaries}
\crefname{prop}{Proposition}{Propositions}
\crefname{defn}{Definition}{Definitions}
\crefname{exm}{Example}{Examples}
\crefname{rem}{Remark}{Remarks}
\crefname{conj}{Conjecture}{Conjectures}
\crefname{quest}{Question}{Questions}
\crefname{section}{Section}{Sections}
\crefname{equation}{\unskip}{\unskip}
\crefname{enumi}{\unskip}{\unskip}
\crefname{subsection}{Subsection}{Subsections}

\newcommand{\ve}{\varepsilon}

\newcommand{\af}{\alpha}

\newcommand{\vf}{\varphi}

\newcommand{\Dl}{\Delta}

\newcommand{\m}{{}^{-1}}
\newcommand{\sst}{\subseteq}
\newcommand{\impl}{\Rightarrow}
\renewcommand{\iff}{\Leftrightarrow}

\newcommand{\ol}{\overline}

\newcommand{\I}{\mathcal{I}}

\newcommand{\ii}[1]{\operatorname{i}(#1)}
\newcommand{\tl}[1]{\operatorname{t}(#1)}
\newcommand{\md}[1]{\operatorname{m}(#1)}
\newcommand{\x}{{\overline x}}
\newcommand{\y}{{\overline y}}
\newcommand{\z}{{\overline z}}
\newcommand{\w}{{\overline w}}
\newcommand{\h}{{\overline h}}
\newcommand{\ex}{e_\x}
\newcommand{\ey}{e_\y}

\newcommand{\eu}{e_\bu}
\newcommand{\ev}{e_\bv}
\newcommand{\ew}{e_\w}
\newcommand{\eh}{e_\h}
\newcommand{\bu}{{\overline u}}
\newcommand{\bv}{{\overline v}}
\newcommand{\X}[1][n]{X^{#1}_\le}
\newcommand{\Y}{Y^n_\le}

\newcommand{\In}[1][X]{I^{n}(#1,R)}

\newcommand{\ld}{\lessdot}

\begin{document}
	\title{Derivations and isomorphisms of $n$-th partial flag incidence algebras}

	\author{Mykola Khrypchenko}
	\address{Departamento de Matem\'atica, Universidade Federal de Santa Catarina,  Campus Trindade, Florian\'opolis, SC, CEP: 88040--900, Brazil}
	\email{nskhripchenko@gmail.com}

	\subjclass[2020]{Primary: 17A36; Secondary: 16S50, 06A11}
	\keywords{Partial flag incidence algebra, incidence algebra, derivation, isomorphism, automorphism}

	\begin{abstract}
		Let $n\ge 3$ be an integer, $X$ a finite poset, $R$ an associative commutative unital ring and $\In$ the $n$-th partial flag incidence algebra of $X$ over $R$. We prove that $I^n(X,R)$ has no nonzero derivations. We also prove that, if $R$ is indecomposable and $Y$ is another finite poset, then every $R$-algebra isomorphism $I^n(X,R)\to I^n(Y,R)$ is induced by a unique order isomorphism $X\to Y$.
	\end{abstract}

	\maketitle

	\tableofcontents

	\section*{Introduction}

Let $X$ be a locally finite poset and $R$ an associative commutative unital ring. The classical incidence algebra $I(X,R)$ of $X$ over $R$ is the $R$-module of maps $f:X\times X\to R$ such that $f(x,y)=0$ whenever $x\not\le y$, equipped with the convolution product~\cite{Rota64,SpDo}. Thus, the elements of $I(X,R)$ can be seen as maps on the set of pairs $(x,y)\in X^2$ with $x\le y$. This construction admits a higher-dimensional analogue: for any integer $n\ge 2$, define an \textit{$n$-flag} as an $n$-tuple $(x_1,\dots,x_n)\in X^n$ with $x_1\le\dots\le x_n$ and consider the $R$-module $I^n(X,R)$ of maps on the set of $n$-flags with values in $R$. It is an $R$-algebra, called the \textit{$n$-th partial flag incidence algebra}, under a convolution-type multiplication. If $n=2$, then $I^n(X,R)$ coincides with $I(X,R)$. The algebra $I^n(X,R)$ was introduced by Wakefield~\cite{Wakefield16} in connection with multi-indexed Whitney numbers, which he used to express the coefficients of the Kazhdan--Lusztig polynomial of a matroid~\cite{Elias-Proudfoot-Wakefield16}. 

Among other properties, Wakefield showed that, for $n\ge 3$, the $n$-th partial flag incidence algebra is non-associative and has neither a left nor a right identity unless $X$ is an antichain. In fact, $I^n(X,R)$ is not even third-power associative for $n\ge 3$ (unless $X$ is an antichain), as was observed in~\cite[Corollary~1.3]{Khr2021}. Because of such an ``extreme'' non-associativity, it was natural to expect that $I^n(X,R)$ has relatively few derivations and automorphisms for $n\ge 3$, in contrast with the classical incidence algebra $I^2(X,R)$ (see~\cite{St,Baclawski72,Kopp,Drozd-Kolesnik07,Kh-aut,Kh-der}). Indeed, for finite posets, we proved in~\cite{Khr2021} that $I^3(X,R)$ admits only trivial (zero) derivations and, whenever $R$ is indecomposable, the only isomorphisms $I^3(X,R)\to I^3(Y,R)$ are those which are induced by order isomorphisms $X\to Y$. As a consequence, under the above assumptions on $X$, $Y$ and $R$, one has $I^3(X,R)\cong I^3(Y,R)\impl X\cong Y$ and $\Aut(I^3(X,R))\cong\Aut(X)$. The approach to the isomorphism problem in~\cite{Khr2021} uses a description of certain commutator submodules of $I^3(X,R)$ that is specific to the case $n=3$ and cannot be extended to $n>3$ (more precisely, \cite[Lemma 2.6]{Khr2021} fails for $n=4$). The purpose of the present paper is to obtain analogous results for every $n\ge 3$ by a different method.

\cref{sec-prelim} fixes the notation and recalls the basic properties of flags and partial flag incidence algebras. In \cref{sec-struct} we establish further structural properties of $I^n(X,R)$. We introduce some operations on the set of flags that will be very useful in \cref{sec-der,sec-iso} and prove several auxiliary results on the products of an arbitrary $f\in\In$ with the natural basis elements of $\In$. Let us also point out \cref{rigid-idemp}, which is a rigidity result for certain idempotents and plays a key role in \cref{sec-iso}. Observe that the statement of \cref{rigid-idemp} fails for classical incidence algebras (see \cref{rigid-idemp-fails}).

In \cref{sec-der} we prove that $I^n(X,R)$ has no nonzero $R$-linear derivations whenever $X$ is finite and $n\ge 3$ (see \cref{Der-I^n=0}). In \cref{sec-iso}, assuming that $X,Y$ are finite and $R$ is indecomposable, we prove that every $R$-algebra isomorphism $I^n(X,R)\to I^n(Y,R)$ is induced by a unique order isomorphism $X\to Y$ (see \cref{iso-I^n(X_R)->I^n(Y_R)}). In particular, $I^n(X,R)\cong I^n(Y,R)\impl X\cong Y$ (see \cref{iso-thrm}) and $\Aut(I^n(X,R))\cong\Aut(X)$ (see \cref{Aut(I^n(X_R))}).

	\section{Preliminaries}\label{sec-prelim}

	\subsection{General assumptions and terminology}
	Throughout the paper $R$ is a nonzero associative commutative unital ring and $R^*$ stands for the group of units of $R$. The word ``algebra'' will mean an $R$-algebra, which is in general non-associative and non-unital. Homomorphisms between algebras are assumed to be $R$-linear. We use the standard notation $\Aut(A)$ for the automorphism group of an algebra $A$.
	
	Given a subset $S$ of an algebra $A$, we denote by $\Span_R (S)$ the $R$-submodule of $A$ generated by $S$. A subset $S\sst A$ is a \textit{basis} of $A$ if $A$ is a free $R$-module over $S$. A \textit{right} (resp. \textit{left}) \textit{ideal} in $A$ is an $R$-submodule $I$ of $A$ such that $a\in I\impl ab\in I$ (resp. $a\in I\impl ba\in I$) for all $a\in I$ and $b\in A$. An \textit{ideal} in $A$ is a subset which is both a left and a right ideal in $A$. The \textit{quotient algebra} $A/I$ of an algebra $A$ by an ideal $I$ in $A$ is the quotient $R$-module $A/I$ with the multiplication $(a+I)(b+I)=ab+I$.

	An element $e\in A$ is an \textit{idempotent}, if $e^2=e$. The set of idempotents of $A$ is denoted by $E(A)$. Two idempotents $e,f\in E(A)$ are \textit{orthogonal}, if $ef=fe=0$. A ring is indecomposable, if it cannot be written as a direct sum of two nonzero ideals. A nonzero associative commutative unital ring is indecomposable if and only if its only idempotents are $0$ and $1$.

	\subsection{Posets}

	Let $(X,\le)$ be a partially ordered set (poset). We use the notations $x\ge y$, $x<y$ and $x>y$ in their standard meanings. 
	Given $x\le y$, the \textit{interval} between $x$ and $y$ in $X$ is the subposet $[x,y]=\{z\in X\mid x\le z\le y\}$. A poset $X$ is said to be \textit{locally finite} if all its intervals are finite. We write $x\ld y$, if $x<y$ and $[x,y]=\{x,y\}$. 
	
	A non-empty subset $C\sst X$ is a \textit{chain} if for any two elements $x,y\in C$ either $x\le y$ or $y\le x$. By the \textit{length} $l(C)$ of a finite chain $C\sst X$ we mean $|C|-1$. The \textit{length} of a finite non-empty poset $X$, denoted by $l(X)$, is the maximum length of chains in $X$. We write $l(x,y)$ for $l([x,y])$. Observe that $x\le z<y\impl l(x,z)<l(x,y)$ and $x<z\le y\impl l(z,y)<l(x,y)$. It follows that $l(x,y)=0\iff x=y$ and $l(x,y)=1\iff x\ld y$.
	
	We denote by $\Max(X)$ (resp. $\Min(X)$) the set of maximal (resp. minimal) elements of $X$.

A map $\vf:X\to Y$ between two posets is \textit{order-preserving} if $x\le y$ in $X$ implies $\vf(x)\le \vf(y)$ in $Y$. An \textit{order isomorphism} $\vf:X\to Y$ is a bijective order-preserving map whose inverse is also order-preserving. An \textit{order automorphism} of a poset $X$ is an order isomorphism $\vf:X\to X$. The group of order automorphisms of $X$ is denoted by $\Aut(X)$.

	\subsection{Flags}\label{sec-flags}

	Let $(X,\le)$ be a poset and $n\ge 2$ an integer. An \textit{$n$-flag} in $X$ is a tuple $\x=(x_1,\dots,x_n)\in X^n$ such that $x_1\le\dots\le x_n$. The set of $n$-flags in $X$ will be denoted by $X^n_\le$. We also define $X^1_\le:=X$. Given $\x,\y\in\X$, write
	\begin{align*}
		\x\le\y\quad\iff\quad x_i\le y_i\text{ for all }1\le i\le n.
	\end{align*}
	Then $\le$ is a partial order on $\X$ (which is the restriction of the product order on $X^n$ to $\X$).

	Given $\x\in X^n_\le$ with $n\ge 2$, define
	\begin{align*}
		\I(\x)=[x_1,x_2]\times\dots\times[x_{n-1},x_n]\sst X^{n-1}_\le.
	\end{align*}
	
	\subsection{Partial flag incidence algebras}\label{sec-pflinc}
	
	Let $X$ be a locally finite poset and $R$ an associative commutative unital ring. The \textit{$n$-th partial flag incidence algebra~\cite{Wakefield16} of $X$ over $R$} is the set $\In$ of maps $f:X^n_\le\to R$ with the usual $R$-module structure and the following multiplication:
	\begin{align}\label{prod-in-I^n}
		(fg)(\x)=\sum_{\y\in\I(\x)}f(x_1,\y)g(\y,x_n).
	\end{align}
	The product \cref{prod-in-I^n} is well-defined, because $\I(\x)$ is a finite set and $(x_1,\y),(\y,x_n)\in\X$ for all $\y\in\I(\x)$.
	In particular, $I^2(X,R)$ is the classical incidence algebra~\cite{Rota64} of $X$ over $R$.
	
	For any $\x\in X^n_\le$ we define $e_{\x}\in I^n(X,R)$ as follows:
	\begin{align*}
		e_{\x}(\bu)=
		\begin{cases}
			1, &\bu=\x,\\
			0, &\mbox{otherwise}.
		\end{cases}
	\end{align*}
	
	\begin{rem}\label{ex-basis}
		If $X$ is finite, then $\left\{e_{\x}\mid \x\in X^n_\le\right\}$ is a basis of $\In$, called the \textit{natural basis} of $\In$.
	\end{rem}

\section{Some properties of flags and partial flag incidence algebras}\label{sec-struct}

\subsection{Operations on flags}
The following operations on flags will be very useful below.
	For $\x\in X^n_\le$ with $n\ge 2$ put
$$
\ii \x=(x_1,\dots,x_{n-1})\in\X[n-1]\quad \text{and}\quad\tl \x=(x_2,\dots,x_n)\in\X[n-1].
$$
If $n\ge 3$, we can also define
\begin{align*}
	\md \x=\tl{\ii\x}=\ii{\tl\x}=(x_2,\dots,x_{n-1})\in\X[n-2].
\end{align*} 
If $n=\sum_{i=1}^k n_i$ and $\ol{x^i}\in\X[n_i]$ with $x^i_{n_i}\le x^{i+1}_1$ for all $1\le i<k$, then 
\begin{align*}
	(\ol{x^1},\dots,\ol{x^k}):=(x^1_1,\dots,x^1_{n_1},x^2_1,\dots,x^2_{n_2},\dots,x^k_1,\dots,x^k_{n_k})\in\X.
\end{align*}
	%
	%

\subsection{Maximal non-constant flags}

A flag $\x\in\X$ is said to be \textit{constant} if $x_1=\dots=x_n$, otherwise $\x$ is \textit{non-constant}. A non-constant flag $\x$ is \textit{maximal}, if it is a maximal element in the subposet of $\X$ consisting of non-constant flags. We will need a description of maximal non-constant flags below.

\begin{lem}\label{max-non-const-flags}
	Maximal non-constant flags in $\X$ are exactly of the form $(x,y,\dots,y)$ with $y\in\Max(X)$ and $x\ld y$.
\end{lem}
\begin{proof}
	Let $y\in\Max(X)$, $x\ld y$ and $\bu=(x,y,\dots,y)\in\X$. Assume that $\bv\ge\bu$ for some non-constant $\bv\in\X$. For all $2\le i\le n$ we have $v_i\ge u_i=y\in\Max(X)$, whence $v_i=y$ for $2\le i\le n$. Since $\bv$ is not constant, $v_1<v_2=y$. On the other hand, $v_1\ge u_1=x$, because $\bv\ge \bu$. Therefore, $x\le v_1<y$, which implies $v_1=x$ due to $x\ld y$. Thus, $\bv=\bu$, i.e. $\bu$ is maximal.
	
	Conversely, suppose that $\bu\in\X$ is a maximal non-constant flag. If $u_i<u_{i+1}$ for some $2\le i<n$, then set $\bv=(u_1,\dots,u_{i-1},u_{i+1},u_{i+1},\dots,u_n)$. Obviously, $\bv\in\X$ and $\bv$ is non-constant (as $u_{i-1}\le u_i<u_{i+1}$). Moreover, $\bv>\bu$, a contradiction. Hence, $u_2=\dots=u_n$. Denote $u_1$ by $x$ and $u_2=\dots=u_n$ by $y$. Clearly, $x<y$, as $\bu$ is non-constant. If there were $z>y$ or $x<w<y$, then $(x,z,\dots,z)$ or $(w,y,\dots,y)$ would be a non-constant flag strictly greater than $\bu$. Consequently, $y\in\Max(X)$ and $x\ld y$.
\end{proof}

\subsection{Products with the natural basis elements}

Let us prove some auxiliary results on the products of an arbitrary $f\in\In$ with the natural basis elements of $\In$.

\begin{prop}\label{product-e_x_1...x_n.e_y_1...y_n}
	Let $n\ge 2$ and $\x,\y\in\X$. If $n=2$, then
	\begin{align*}
		e_{\x}e_{\y}=
		\begin{cases}
			e_{(x_1,y_2)}, & \tl\x=\ii\y,\\
			0, & \text{otherwise}.
		\end{cases}
	\end{align*}
	If $n\ge 3$, then
	\begin{align*}
		e_{\x}e_{\y}=
		\begin{cases}
			\sum_{\z\in\I(\tl\x)} e_{(x_1,\z,y_n)}, & \tl\x=\ii\y,\\
			0, & \text{otherwise}.
		\end{cases}
	\end{align*}
\end{prop}
\begin{proof}
	If $n=2$, this is the classical incidence algebra product formula. If $n\ge 3$, this is \cite[Proposition 1.2]{Khr2021}.
\end{proof}

\begin{lem}
	Let $f\in \In$ and $\x,\y\in\X$. Then for all $\z\in\X$ we have
	\begin{align}
		(\ex f)(\z)&=
		\begin{cases}
			f(\tl\x,z_n), & z_1=x_1\text{ and }\tl\x\in\I(\z),\\
			0, & \text{otherwise}; 
		\end{cases}\label{(e_xf)(z)=f(u_z_n)}
		\\
		(f\ey)(\z)&=
		\begin{cases}
			f(z_1,\ii\y), & z_n=y_n\text{ and }\ii\y\in\I(\z),\\
			0, & \text{otherwise}. 
		\end{cases}\label{(fe_y)(z)=f(z_1_v)}
	\end{align}
\end{lem}
\begin{proof}
	By \cref{prod-in-I^n}
	\begin{align*}
		(\ex f)(\z)=\sum_{\w\in\I(\z)}\ex(z_1,\w)f(\w,z_n).
	\end{align*}
	We have $\ex(z_1,\w)\ne 0\iff z_1=x_1$ and $\tl\x=\w\in\I(\z)$,
	in which case $\ex(z_1,\w)f(\w,z_n)=f(\tl\x,z_n)$. This proves \cref{(e_xf)(z)=f(u_z_n)}. The proof of \cref{(fe_y)(z)=f(z_1_v)} is similar.
\end{proof}

Given $x\in X$, write $e_x:=e_{(x,\dots,x)}$ for short. 
\begin{rem}\label{e_x-ort-idemp}
	It is easy to see by \cref{product-e_x_1...x_n.e_y_1...y_n} that $\{e_x\}_{x\in X}$ is a set of orthogonal idempotents of $\In$.
\end{rem}

\begin{cor}\label{e_xf-and-fe_x}
	Let $f\in \In$ and $x\in X$. Then for all $\z\in\X$ we have
	\begin{align}
		(e_x f)(\z)&=
		\begin{cases}
			f(\z), & \ii\z=(x,\dots,x),\\
			0, & \text{otherwise}; 
		\end{cases}\label{(e_xf)(z)=f(z)}
		\\
		(fe_x)(\z)&=
		\begin{cases}
			f(\z), & \tl\z=(x,\dots,x),\\
			0, & \text{otherwise}. 
		\end{cases}\label{(fe_y)(z)=f(z)}
	\end{align}
	In particular, 
	\begin{align}\label{e_x(e_x)f-and-(fe_x)e_x}
		e_x(e_xf)=e_x f\text{ and }(fe_x)e_x=fe_x.
	\end{align}
\end{cor}
\begin{proof}
	Let $z_1=x$ and $\tl{x,\dots,x}\in\I(\z)$. Since $\tl{x,\dots,x}=(x,\dots,x)$, we have 
	\begin{align*}
		z_1\le x\le z_2\le x\le z_3\le\dots\le z_{n-1}\le x\le z_n,
	\end{align*}
	whence $z_2=\dots=z_{n-1}=x$. Together with $z_1=x$, we get $\ii\z=(x,\dots,x)$. Conversely, if $\ii\z=(x,\dots,x)$, then obviously $z_1=x$ and $\tl{x,\dots,x}=(x,\dots,x)\in\I(\z)$. In this case, $(\tl{x,\dots,x},z_n)=(x,\dots,x,z_n)=(\ii\z,z_n)=\z$. Hence, \cref{(e_xf)(z)=f(z)} follows from \cref{(e_xf)(z)=f(u_z_n)}. Similarly, \cref{(fe_y)(z)=f(z)} is a particular case of \cref{(fe_y)(z)=f(z_1_v)}.
\end{proof}

\begin{cor}
	Let $f\in \In$ and $\z\in \X$. Then 
	\begin{align}\label{e_(z_1_i(z))f-and-fe_(t(z)_z_n)}
		(e_{(z_1,\ii\z)} f)(\z)=f(\z)=(fe_{(\tl\z,z_n)})(\z).
	\end{align}
\end{cor}
\begin{proof}
	Set $\x=(z_1,\ii\z)$. Since $z_1=x_1$ and $\tl\x=\ii\z\in\I(\z)$, by \cref{(e_xf)(z)=f(u_z_n)} we have
	$(\ex f)(\z)=f(\tl\x,z_n)=f(\ii\z,z_n)=f(\z)$, proving the first equality of \cref{e_(z_1_i(z))f-and-fe_(t(z)_z_n)}. Similarly, the second equality of \cref{e_(z_1_i(z))f-and-fe_(t(z)_z_n)} follows by applying \cref{(fe_y)(z)=f(z_1_v)} with $\y=(\tl\z,z_n)$.
\end{proof}

\subsection{The subalgebra $D^n(X,R)$ and the ideal $J^n(X,R)$}
\begin{defn}
	Given $f\in\In$, define the \textit{diagonal} of $f$ to be $f_D\in\In$ such that
	\begin{align}\label{f_D-defn}
		f_D(\x)=
		\begin{cases}
			f(\x), & \x\text{ is constant},\\
			0, & \text{otherwise}.
		\end{cases}
	\end{align}
\end{defn}

\begin{prop}\label{f-mapsto-f(y_..._y)-and-f-mapsto-f_D}
	Let $X$ be an arbitrary locally finite poset.
	\begin{enumerate}
		\item\label{f-mapsto-f(y_..._y)-homo} For each $x\in X$ the map $f\mapsto f(x,\dots,x)$ is a homomorphism from $\In$ onto $R$.
		\item\label{f-mapsto-f_D-endo} The map $f\mapsto f_D$ is an endomorphism of $\In$.
	\end{enumerate}
\end{prop}
\begin{proof}
	\cref{f-mapsto-f(y_..._y)-homo} Given $x\in X$, set $\bu:=(x,\dots,x)\in\X$. It is obvious that $f\mapsto f(\bu)$ is $R$-linear. Now, let $f,g\in\In$. Since $\I(\bu)=\{(x,\dots,x)\}\sst\X[n-1]$, by \cref{prod-in-I^n} we have $(fg)(\bu)=f(\bu)g(\bu)$, so $f\mapsto f(\bu)$ is a homomorphism. It is surjective, as $re_x\mapsto r$ for all $r\in R$.
	
	\cref{f-mapsto-f_D-endo} The linearity of $f\mapsto f_D$ is obvious. Now, let $f,g\in\In$ and $\x\in\X$. If $\x$ is constant, say $x_i=x$, $1\le i\le n$, then using \cref{f_D-defn,f-mapsto-f(y_..._y)-homo} we have
	\begin{align}\label{(fg)(x)=f(x)g(x)}
		(fg)_D(\x)=(fg)(\x)=f(\x)g(\x)=f_D(\x)g_D(\x).
	\end{align}
	If $\x$ is non-constant, then for any $\y\in\I(\x)$ either $(x_1,\y)$ or $(\y,x_n)$ is non-constant. Indeed, otherwise $x_i\le x_1\le x_{i+1}$ for all $1\le i<n$ and $x_i\le x_n\le x_{i+1}$ for all $1\le i<n$. Since $\x\in\X$, then $x_1\le x_i\le x_n$ for all $1\le i\le n$. It follows that $x_1=x_i$ for all $1\le i<n$ and $x_n=x_i$ for all $1<i\le n$, so $\x$ is constant, a contradiction. Hence,
	\begin{align*}
		(f_Dg_D)(\x)=\sum_{\y\in\I(\x)}f_D(x_1,\y)g_D(\y,x_n)=0=(fg)_D(\x)
	\end{align*}
	by \cref{prod-in-I^n}.
\end{proof}

\begin{cor}\label{J-and-I^n/J^n}
	The subsets
	\begin{align*}
		J^n(X,R)=\{f\in\In\mid f_D=0\}\text{ and }D^n(X,R)=\{f\in\In\mid f=f_D\}
	\end{align*}
	are an ideal and a subalgebra of $\In$, respectively. Moreover,
	\begin{align}\label{I^n/J^n-cong-D^n}
		\In/J^n(X,R)\cong D^n(X,R)\cong\prod_{x\in X}R.
	\end{align}
	In particular, $D^n(X,R)$ is commutative.
\end{cor}
\begin{proof}
	The first statement is due to the fact that $J^n(X,R)$ and $D^n(X,R)$ are the kernel and the image of $f\mapsto f_D$, respectively. It also immediately implies the first isomorphism of \cref{I^n/J^n-cong-D^n}. The subalgebra $D^n(X,R)$ is in a one-to-one correspondence with $\prod_{x\in X}R$ via $f\leftrightarrow(f(x,\dots,x))_{x\in X}$, which is obviously $R$-linear. It is also multiplicative by \cref{(fg)(x)=f(x)g(x)}. So, the second isomorphism of \cref{I^n/J^n-cong-D^n} holds.
\end{proof}

\begin{rem}\label{basis-J^n}
	When $X$ is finite, the set $\{\ex\mid\x\text{ is non-constant}\}$ is a basis of $J^n(X,R)$.
\end{rem}

\subsection{The rigidity of idempotents}

The following result will play a key role in \cref{sec-iso}.
\begin{prop}\label{rigid-idemp}
	Let $n\ge 3$ and $X$ be a locally finite poset. Fix $x\in X$ and assume that $\ve\in \In$ satisfies
	\begin{enumerate}
		\item\label{ve_D-is-e_x} $\ve_D=e_x$;
		\item\label{ve-idemp} $\ve^2=\ve$;
		\item\label{ve(ve.f)-and-(f.ve)ve} $\ve(\ve f)=\ve f$ and $(f\ve)\ve=f\ve$ for all $f\in \In$.
	\end{enumerate}
	Then $\ve=e_x$.
\end{prop}
\begin{proof}
	Set $\rho=\ve-e_x\in J^n(X,R)$. Since $e_x^2=e_x$, then \cref{ve-idemp} is equivalent to
	\begin{align}\label{rho=e_x.rho+rho.e_x+rho^2}
		\rho=e_x\rho+\rho e_x+\rho^2.
	\end{align}
	Furthermore, in view of \cref{e_x(e_x)f-and-(fe_x)e_x}, condition \cref{ve(ve.f)-and-(f.ve)ve} holds if and only if
	\begin{align}
		\rho f&=e_x(\rho f)+\rho(e_xf)+\rho(\rho f), \label{rho f=e_x(rho.f)+rho(e_xf)+rho(rho.f)}\\
		f\rho&=(f\rho)e_x+(fe_x)\rho+(f\rho)\rho. \label{f.rho=(f.rho)e_x+(fe_x).rho+(f.rho).rho}
	\end{align}
	
	We claim that for all non-constant $\bu,\bv\in\X$:
	\begin{align}\label{u_1=v_1_u_n=v_n_t(u)=i(v)=>rho(u)rho(v)=0}
		u_1=v_1,\ u_n=v_n\ \text{and}\ \tl\bu=\ii\bv\quad \impl\quad \rho(\bu)\rho(\bv)=0.
	\end{align}
	To prove \cref{u_1=v_1_u_n=v_n_t(u)=i(v)=>rho(u)rho(v)=0}, set $\w=(\tl\bv,v_n)$, apply \cref{rho f=e_x(rho.f)+rho(e_xf)+rho(rho.f)} with $f=\ew$ and evaluate each term at $\bu$. Observe that $\ii\w=\tl\bv\not\in\I(\bu)$, since otherwise $u_{i-1}\le v_i\le u_i$ for all $2\le i\le n$, which together with $\tl\bu=\ii\bv$ (i.e. $u_i=v_{i-1}$ for all $2\le i\le n$) would imply $v_i\le v_{i-1}$ for all $2\le i\le n$, whence $\bv$ is constant, a contradiction. Therefore, $(\rho f)(\bu)=(\rho \ew)(\bu)=0$ by \cref{(fe_y)(z)=f(z_1_v)}. It follows from \cref{(e_xf)(z)=f(z)} that $(e_x(\rho f))(\bu)=0$ as well. Furthermore, $e_xf=e_xe_\w\in\{0,\ew\}$ by \cref{(e_xf)(z)=f(z)}. Hence, $(\rho(e_xf))(\bu)\in\{0,(\rho\ew)(\bu)\}=\{0\}$. Finally, by \cref{prod-in-I^n,(fe_y)(z)=f(z_1_v)} we have
	\begin{align*}
		(\rho(\rho f))(\bu)&=\sum_{\z\in\I(\bu)}\rho(u_1,\z)(\rho\ew)(\z,u_n)=\sum_{\z\in\I(\bu),\ \ii\w\in\I(\z,u_n)}\rho(u_1,\z)\rho(z_1,\ii\w).
	\end{align*}
	Now, 
	\begin{align*}
		\z\in\I(\bu)&\iff u_i\le z_i\le u_{i+1}\text{ for all }1\le i\le n-1,\\
		\ii\w\in\I(\z,u_n)&\iff z_i\le v_{i+1}\le z_{i+1}\text{ for all }1\le i\le n-2\text{ and }z_{n-1}\le v_n\le u_n.
	\end{align*}
	Since $\tl\bu=\ii\bv$, we have $u_{i+1}=v_i$ for all $1\le i\le n-1$. Then $z_i\le u_{i+1}\iff z_i\le v_i$ for all $1\le i\le n-1$. Together with $v_{i+1}\le z_{i+1}$ for all $1\le i\le n-2$ this gives $z_i=v_i$ for all $2\le i\le n-1$. Now, $u_1\le z_1\le u_2=v_1$ together with $u_1=v_1$ gives $z_1=v_1$. Hence,
	\begin{align*}
		\z\in\I(\bu)\text{ and }\ii\w\in\I(\z,u_n)\impl \z=\ii\bv=\tl\bu.
	\end{align*}
	The converse implication also holds, because $\tl\bu\in\I(\bu)$ and $\ii\w=\tl\bv\in\I(\bv)=\I(\ii\bv,v_n)=\I(\ii\bv,u_n)$. Thus,
	\begin{align*}
		(\rho(\rho f))(\bu)=\rho(u_1,\tl\bu)\rho(v_1,\tl\bv)=\rho(\bu)\rho(\bv).
	\end{align*}
	Then \cref{rho f=e_x(rho.f)+rho(e_xf)+rho(rho.f)} with $f=\ew$ evaluated at $\bu$ results in $0=0+0+\rho(\bu)\rho(\bv)$, which completes the proof of \cref{u_1=v_1_u_n=v_n_t(u)=i(v)=>rho(u)rho(v)=0}.
	
	Now proceed to the proof that $\rho=0$. Assume that $\rho\ne 0$ and fix $\z\in\X$ such that $\rho(\z)\ne 0$ and $l(z_1,z_n)\le l(h_1,h_n)$ for all $\h\in\X$ with $\rho(\h)\ne 0$. Observe that $\z$ is non-constant since $\rho\in J^n(X,R)$.
	
	\textit{Case 1:} $\ii\z\ne (x,\dots,x)$ and $\tl\z\ne (x,\dots,x)$. Then evaluate \cref{rho=e_x.rho+rho.e_x+rho^2} at $\z$. By \cref{(e_xf)(z)=f(z),(fe_y)(z)=f(z)} we have $(e_x\rho)(\z)=(\rho e_x)(\z)=0$. Then 
	\begin{align*}
		\rho(\z)=\rho^2(\z)=\sum_{\w\in\I(\z)}\rho(z_1,\w)\rho(\w,z_n).
	\end{align*}
	For all $\w\in\I(\z)$ we have $l(z_1,w_{n-1})\le l(z_1,z_n)$ (as $z_1\le w_{n-1}\le z_n$) and $l(w_1,z_n)\le l(z_1,z_n)$ (as $z_1\le w_1\le z_n$). If, moreover, $\rho(z_1,\w)\rho(\w,z_n)\ne 0$, then $\rho(z_1,\w)\ne 0$ and $\rho(\w,z_n)\ne 0$, which by the minimality of $l(z_1,z_n)$ imply $w_{n-1}=z_n$ and $w_1=z_1$, respectively. But this contradicts \cref{u_1=v_1_u_n=v_n_t(u)=i(v)=>rho(u)rho(v)=0} with $\bu=(z_1,\w)$ and $\bv=(\w,z_n)$.
	
	\textit{Case 2:} $\ii\z=(x,\dots,x)$. Then $z_1=x<z_n$. Set $\h=(\tl\z,z_n)$. Note that $\ii\h\ne (x,\dots,x)$, because $h_{n-1}=z_n\ne x$. Therefore, $e_x\eh=0$ by \cref{product-e_x_1...x_n.e_y_1...y_n}, and \cref{rho f=e_x(rho.f)+rho(e_xf)+rho(rho.f)} gives
	\begin{align}\label{rho.e_h=e_x(rho.e_h)+rho(rho.e_h)}
		\rho\eh=e_x(\rho\eh)+\rho(\rho\eh).
	\end{align}
	We first evaluate \cref{rho.e_h=e_x(rho.e_h)+rho(rho.e_h)} at $\h$.
	Since $n\ge 3$, then $h_1=z_2=x=z_1$. Obviously, $\ii\h\in\I(\h)$, so by \cref{(fe_y)(z)=f(z_1_v)} we have
	\begin{align}\label{(rho.e_h)(h)=rho(z)}
		(\rho\eh)(\h)=\rho(h_1,\ii\h)=\rho(z_1,\tl\z)=\rho(\z).
	\end{align}
	Furthermore, since $\ii\h\ne (x,\dots,x)$, then 
	\begin{align}\label{(e_x(rho.e_h))(h)=0}
		(e_x(\rho\eh))(\h)=0
	\end{align}
	by \cref{(e_xf)(z)=f(z)}. Finally, by \cref{prod-in-I^n} we have
	\begin{align*}
		(\rho(\rho\eh))(\h)=\sum_{\w\in\I(\h)}\rho(h_1,\w)(\rho\eh)(\w,h_n).
	\end{align*}
	If $(\rho\eh)(\w,h_n)\ne 0$ for some $\w\in\I(\h)$, then $\ii\h\in\I(\w,h_n)$ by \cref{(fe_y)(z)=f(z_1_v)}. However, $\w\in\I(\h)\impl w_i\ge h_i$ for all $1\le i\le n-1$, while $\ii\h\in\I(\w,h_n)\impl h_i\ge w_i$ for all $1\le i\le n-1$. Hence, $\w=\ii\h$, which together with \cref{(rho.e_h)(h)=rho(z)} gives
	\begin{align}\label{rho(rho.e_h)(h)=rho(z)^2}
		(\rho(\rho\eh))(\h)=\rho(h_1,\ii\h)(\rho\eh)(\ii\h,h_n)=\rho(z_1,\tl\z)(\rho\eh)(\h)=\rho(\z)^2.
	\end{align}
	Combining \cref{rho.e_h=e_x(rho.e_h)+rho(rho.e_h),(rho.e_h)(h)=rho(z),(e_x(rho.e_h))(h)=0,rho(rho.e_h)(h)=rho(z)^2} we conclude that
	\begin{align}\label{rho(z)=rho(z)^2}
		\rho(\z)=\rho(\z)^2.
	\end{align}
	
	Now, evaluate \cref{rho.e_h=e_x(rho.e_h)+rho(rho.e_h)} at $\z$. 
	Since $\ii\z=(x,\dots,x)$, then 
	\begin{align}\label{(e_x(rho.e_h))(z)=(rho.e_h)(z)}
		(e_x(\rho\eh))(\z)=(\rho\eh)(\z)
	\end{align}
	by \cref{(e_xf)(z)=f(z)}. Furthermore, by \cref{prod-in-I^n} we have
	\begin{align*}
		(\rho(\rho\eh))(\z)=\sum_{\w\in\I(\z)}\rho(z_1,\w)(\rho\eh)(\w,z_n).
	\end{align*} 
	Let $\w\in\I(\z)$ with $\rho(z_1,\w)\ne 0$. Since $w_{n-1}\le z_n$, then $l(z_1,w_{n-1})\le l(z_1,z_n)$, so the minimality of $l(z_1,z_n)$ implies $w_{n-1}=z_n$. It follows from $\ii\z=(x,\dots,x)$ that $\ii\w=(x,\dots,x)$. Then
	\begin{align*}
		(z_1,\w)&=(z_1,x,\dots,x,z_n)=(x,\dots,x,z_n)=(\ii\z,z_n)=\z,\\
		(\w,z_n)&=(x,\dots,x,z_n,z_n)=(\tl\z,z_n)=\h.
	\end{align*}
	Therefore, together with \cref{(rho.e_h)(h)=rho(z)} we have
	\begin{align}\label{(rho(rho.e_h))(z)=rho(z)^2}
		(\rho(\rho\eh))(\z)=\rho(\z)(\rho\eh)(\h)=\rho(\z)^2.
	\end{align}
	Combining \cref{rho.e_h=e_x(rho.e_h)+rho(rho.e_h),(e_x(rho.e_h))(z)=(rho.e_h)(z),(rho(rho.e_h))(z)=rho(z)^2}, we conclude that
	\begin{align}\label{rho(z)^2=0}
		\rho(\z)^2=0.
	\end{align}
	Thus, $\rho(\z)=0$ thanks to \cref{rho(z)=rho(z)^2,rho(z)^2=0}, a contradiction.
	
	\textit{Case 3:} $\tl\z=(x,\dots,x)$. This case is symmetric to Case 2. Setting $\h=(z_1,\ii\z)$ and evaluating \cref{f.rho=(f.rho)e_x+(fe_x).rho+(f.rho).rho} at $\h$ and $\z$, we similarly get $\rho(\z)=0$, which is a contradiction.
	
	Thus, all the cases lead to a contradiction, proving that $\rho=0$, i.e. $\ve=e_x$.
\end{proof}

\begin{rem}\label{rigid-idemp-fails}
	The statement of \cref{rigid-idemp} fails for $n=2$ (unless $X$ is an antichain), as any idempotent $\ve$ conjugate to $e_x\in I^2(X,R)$ will also satisfy \cref{ve_D-is-e_x,ve-idemp,ve(ve.f)-and-(f.ve)ve}. 
\end{rem}

\section{Derivations}\label{sec-der}

Denote by $\Der(\In)$ the $R$-module of $R$-linear derivations of $\In$. Our goal is to prove that $\Der(\In)=\{0\}$. This will be achieved as a consequence of a series of technical lemmas.


\begin{lem}\label{D(e_x)(e_w)=0-t(x)-not-in-I(w)}
	Let $\Dl\in \Der(\In)$ and $\x,\w\in\X$ with $\tl\x\ne\tl\w$. Then $\Dl(\ex)(\w)=0$, unless $x_1=w_1$ and $\tl\x\in\I(\w)$.
\end{lem}
\begin{proof}
	Take $\y=(\tl\w,w_n)$. Then $\ii\y=\tl\w\ne\tl\x$, so $\ex \ey=0$ by \cref{product-e_x_1...x_n.e_y_1...y_n}. It follows that $\Dl(\ex)\ey+\ex \Dl(\ey)=0$. Since $w_n=y_n$ and $\ii\y=\tl\w\in\I(\w)$, by \cref{(fe_y)(z)=f(z_1_v)} we have 
	\begin{align*}
		(\Dl(\ex)\ey)(\w)=\Dl(\ex)(w_1,\ii\y)=\Dl(\ex)(w_1,\tl\w)=\Dl(\ex)(\w).
	\end{align*}
	Now, \cref{(e_xf)(z)=f(u_z_n)} shows that $(\ex \Dl(\ey))(\w)=0$, unless $w_1=x_1$ and $\tl\x\in\I(\w)$.
\end{proof}

Symmetrically, we get the following.
\begin{lem}\label{D(e_x)(e_w)=0-i(x)-not-in-I(w)}
	Let $\Dl\in \Der(\In)$ and $\x,\w\in\X$ with $\ii\x\ne\ii\w$. Then $\Dl(\ex)(\w)=0$, unless $x_n=w_n$ and $\ii\x\in\I(\w)$.
\end{lem}
\begin{proof}
	Take $\y=(w_1,\ii\w)$. Then $\ey \ex=0$ by \cref{product-e_x_1...x_n.e_y_1...y_n}, so $\Dl(\ey)\ex+\ey \Dl(\ex)=0$. By \cref{(e_xf)(z)=f(u_z_n)} we have $(\ey \Dl(\ex))(\w)=\Dl(\ex)(\w)$. Furthermore, in view of \cref{(fe_y)(z)=f(z_1_v)}, $(\Dl(\ey)\ex)(\w)=0$, unless $x_n=w_n$ and $\ii\x\in\I(\w)$.
\end{proof}

\begin{lem}\label{D(e_x)(e_w)=0-w_1-ne-x_1}
	Assume that $n\ge 3$. Let $\Dl\in \Der(\In)$ and $\x,\w\in\X$ with $w_1\ne x_1$. Then $\Dl(\ex)(\w)=0$.
\end{lem}
\begin{proof}
	Take $\y=(w_1,\ii\w)$. Since $x_1\ne w_1$, then $\ii\x\ne\ii\w=\tl\y$, so $\ey \ex=0$ by \cref{product-e_x_1...x_n.e_y_1...y_n}. It follows that $\Dl(\ey)\ex+\ey \Dl(\ex)=0$. Set $\z=(w_1,\ii{\ii \w},w_n)$. Observe that $x_1\not\in[z_1,z_2]=[w_1,w_1]=\{w_1\}$ because $w_1\ne x_1$. Hence, $\ii\x\not\in\I(\z)$, and therefore $(\Dl(\ey)\ex)(\z)=0$ by \cref{(fe_y)(z)=f(z_1_v)}. Now, $z_1=w_1=y_1$ and
	\begin{align*}
		\tl\y=\ii\w\in[w_1,w_1]\times[w_1,w_2]\times\dots\times[w_{n-3},w_{n-2}]\times[w_{n-2},w_n]=\I(\z).
	\end{align*}
	Hence, $(\ey \Dl(\ex))(\z)=\Dl(\ex)(\tl\y,z_n)=\Dl(\ex)(\ii\w,w_n)=\Dl(\ex)(\w)$ by \cref{(e_xf)(z)=f(u_z_n)}.
\end{proof}

Symmetrically, we get the following.
\begin{lem}\label{D(e_x)(e_w)=0-w_n-ne-x_n}
	Assume that $n\ge 3$. Let $\Dl\in \Der(\In)$ and $\x,\w\in\X$ with $w_n\ne x_n$. Then $\Dl(\ex)(\w)=0$.
\end{lem}
\begin{proof}
	Take $\y=(\tl\w,w_n)$. Then $\ex \ey=0$ by \cref{product-e_x_1...x_n.e_y_1...y_n}, whence $\Dl(\ex)\ey+\ex \Dl(\ey)=0$. Define $\z=(w_1,\tl{\tl \w},w_n)$. Then $\tl\x\not\in\I(\z)$, as $x_n\not\in[z_{n-1},z_n]=[w_n,w_n]$. Therefore, $(\ex \Dl(\ey))(\z)=0$ by \cref{(e_xf)(z)=f(u_z_n)}. Now, $z_n=w_n=y_n$ and
	\begin{align*}
		\ii\y=\tl\w\in[w_1,w_3]\times[w_3,w_4]\times\dots\times[w_{n-1},w_n]\times[w_n,w_n]=\I(\z).
	\end{align*}
	Hence, $(\Dl(\ex)\ey)(\z)=\Dl(\ex)(z_1,\ii\y)=\Dl(\ex)(\w)$ by \cref{(fe_y)(z)=f(z_1_v)}.
\end{proof}

\begin{lem}\label{D(e_x)(w)=0-x-ne-w}
	Assume that $n\ge 3$. Let $\Dl\in \Der(\In)$ and $\x,\w\in\X$ with $\x\ne\w$. Then $\Dl(\ex)(\w)=0$.
\end{lem}
\begin{proof}
	If $w_1\ne x_1$ or $w_n\ne x_n$, then the result follows from \cref{D(e_x)(e_w)=0-w_1-ne-x_1} or \cref{D(e_x)(e_w)=0-w_n-ne-x_n}, respectively. So, assume that $w_1=x_1$ and $w_n=x_n$. Then $\x\ne\w$ implies that $\tl\x\ne \tl\w$ and $\ii\x\ne \ii\w$. If $\tl\x\not\in\I(\w)$ or $\ii\x\not\in\I(\w)$, then the result follows from \cref{D(e_x)(e_w)=0-t(x)-not-in-I(w)} or \cref{D(e_x)(e_w)=0-i(x)-not-in-I(w)}, respectively. So, assume that $\tl\x\in\I(\w)$ and $\ii\x\in\I(\w)$. Then $x_i\in[w_{i-1},w_i]$ for all $2\le i\le n$ and $x_i\in[w_i,w_{i+1}]$ for all $1\le i\le n-1$. In particular, $w_i\le x_i\le w_i$, i.e. $w_i=x_i$, for all $2\le i\le n-1$. Together with the assumption that $w_1=x_1$ and $w_n=x_n$ this gives $\x=\w$, a contradiction.
\end{proof}

\begin{lem}\label{D(e_x)(x)+D(e_y)(y)=0-or-sum}
	Assume that $n\ge 3$. Let $\Dl\in \Der(\In)$ and $\x,\y\in\X$ with $\tl\x=\ii\y$. Then for all $\z\in\I(\tl\x)$ we have
	\begin{align}\label{D(e_x)(x)+D(e_y)(y)=D(e_(x_1_z_y_n))(x_1_z_y_n)}
		\Dl\left(e_{(x_1,\z,y_n)}\right)(x_1,\z,y_n)=\Dl(\ex)(\x)+\Dl(\ey)(\y).
	\end{align}
\end{lem}
\begin{proof}
	By \cref{D(e_x)(w)=0-x-ne-w} we have $\Dl(\ex)=\Dl(\ex)(\x)\ex$ and $\Dl(\ey)=\Dl(\ey)(\y)\ey$. Then
	\begin{align*}
		\Dl(\ex\ey)=\Dl(\ex)\ey+\ex \Dl(\ey)=(\Dl(\ex)(\x)+\Dl(\ey)(\y))\sum_{\z\in\I(\tl\x)}e_{(x_1,\z,y_n)}
	\end{align*}
	by \cref{product-e_x_1...x_n.e_y_1...y_n}.
	On the other hand, by \cref{product-e_x_1...x_n.e_y_1...y_n,D(e_x)(w)=0-x-ne-w},
	\begin{align*}
		\Dl(\ex\ey)=\sum_{\z\in\I(\tl\x)} \Dl\left(e_{(x_1,\z,y_n)}\right)=\sum_{\z\in\I(\tl\x)}\Dl\left(e_{(x_1,\z,y_n)}\right)(x_1,\z,y_n)e_{(x_1,\z,y_n)}.
	\end{align*}
	Hence, we get \cref{D(e_x)(x)+D(e_y)(y)=D(e_(x_1_z_y_n))(x_1_z_y_n)} for all $\z\in\I(\tl\x)$.
\end{proof}

\begin{thrm}\label{Der-I^n=0}
	Assume that $n\ge 3$ and $X$ is finite. Then $\Der(\In)=\{0\}$.
\end{thrm}
\begin{proof}
	Let $\Dl\in \Der(\In)$. Given $\x\in\X$, applying \cref{D(e_x)(x)+D(e_y)(y)=0-or-sum} with $\y=(\tl\x,x_n)$ and taking $\z=\md\x\in\I(\tl\x)$ in \cref{D(e_x)(x)+D(e_y)(y)=D(e_(x_1_z_y_n))(x_1_z_y_n)}, we get $\Dl(\ex)(\x)=\Dl(\ex)(\x)+\Dl(\ey)(\y)$, whence $\Dl(\ey)(\y)=0$, i.e.
	\begin{align}\label{D(e_(t(x)_x_n))(t(x)_x_n)=0}
		\Dl\left(e_{(\tl\x,x_n)}\right)(\tl\x,x_n)=0
	\end{align}
	for all $\x\in\X$. Similarly, given $\y\in\X$, applying \cref{D(e_x)(x)+D(e_y)(y)=0-or-sum} with $\x=(y_1,\ii\y)$ and taking $\z=\md\y\in\I(\ii\y)=\I(\tl\x)$ in \cref{D(e_x)(x)+D(e_y)(y)=D(e_(x_1_z_y_n))(x_1_z_y_n)}, we get $\Dl(\ey)(\y)=\Dl(\ex)(\x)+\Dl(\ey)(\y)$, whence $\Dl(\ex)(\x)=0$, i.e.
	\begin{align}\label{D(e_(y_1_i(y)))(y_1_i(y))=0}
		\Dl\left(e_{(y_1,\ii\y)}\right)(y_1,\ii\y)=0
	\end{align}
	for all $\y\in\X$.
	
	Finally, for any $\w\in\X$ set $\x=(w_1,\ii{\ii\w},w_n)$ and $\y=(\ii{\ii\w},w_n,w_n)$. Observe that $\tl\x=\ii\y$ and
	\begin{align*}
		\md\w\in[w_1,w_2]\times\dots\times[w_{n-3},w_{n-2}]\times[w_{n-2},w_n]=\I(\ii{\ii\w},w_n)=\I(\tl\x).
	\end{align*}
	Hence, $\Dl(\ew)(\w)=\Dl(\ex)(\x)+\Dl(\ey)(\y)$ by \cref{D(e_x)(x)+D(e_y)(y)=D(e_(x_1_z_y_n))(x_1_z_y_n)}. However, $\x=(y_1,\ii\y)$ and $\y=(\tl\x,x_n)$, so $\Dl(\ex)(\x)=\Dl(\ey)(\y)=0$ by \cref{D(e_(t(x)_x_n))(t(x)_x_n)=0,D(e_(y_1_i(y)))(y_1_i(y))=0}. Consequently, $\Dl(\ew)(\w)=0$ for all $\w\in\X$. Together with \cref{D(e_x)(w)=0-x-ne-w} this results in $\Dl(\ew)=0$ for all $\w\in\X$. Thus, $\Dl=0$ in view of \cref{ex-basis}.
\end{proof}

\section{Isomorphisms}\label{sec-iso}

We first introduce the natural class of isomorphisms between $n$-th partial flag incidence algebras. Given an order-preserving map $\psi:X\to Y$ and $\x\in\X$, define 
\begin{align*}
	\psi(\x):=(\psi(x_1),\dots,\psi(x_n))\in\Y. 
\end{align*}
If, moreover, $\psi$ is an order isomorphism, then it is easy to see that $\Phi_\psi:\In\to\In[Y]$ given by
\begin{align*}
	\Phi_\psi(f)(\y)=f(\psi\m(\y))
\end{align*}
for all $f\in\In$ and $\y\in\Y$ is an algebra isomorphism. Observe that
\begin{align*}
	\Phi_\psi(e_{\x})=e_{\psi(\x)}
\end{align*}
for all $\x\in\X$. We are going to show that, whenever $n\ge 3$, $X$ and $Y$ are finite and $R$ is indecomposable, any isomorphism $\In\to\In[Y]$ is $\Phi_\psi$ for some order isomorphism $\psi:X\to Y$.

We start with a lemma that holds for an arbitrary homomorphism $\Phi:\In\to I^n(Y,R)$, under the assumption that $X$ is finite.
\begin{lem}\label{Phi(J^n)-sst-J^n}
	Let $n\ge 3$, $X$ be finite and $\Phi:\In\to I^n(Y,R)$ a (not necessarily bijective) algebra homomorphism. Then $\Phi(J^n(X,R))\sst J^n(Y,R)$.
\end{lem}
\begin{proof}
	In view of \cref{basis-J^n} it is enough to prove that $\Phi(\eu)\in J^n(Y,R)$ for any non-constant $\bu\in\X$. If $\bu$ is maximal, then $\bu=(x,y,\dots,y)$ for some $x\ld y$ with $y\in\Max(X)$ by \cref{max-non-const-flags}. Then $\eu e_y=\eu$ and $e_y\eu=0$ by \cref{product-e_x_1...x_n.e_y_1...y_n}. Using \cref{f-mapsto-f(y_..._y)-and-f-mapsto-f_D}\cref{f-mapsto-f_D-endo} and \cref{J-and-I^n/J^n} we have
	\begin{align}\label{Phi(e_u)=0-u-maximal}
		\Phi(\eu)_D=\Phi(\eu e_y-e_y\eu)_D=\Phi(\eu)_D\Phi(e_y)_D-\Phi(e_y)_D\Phi(\eu)_D=0,
	\end{align}
	showing that $\Phi(\eu)\in J^n(Y,R)$. If $\bu$ is not maximal, then take $\bv=(\tl\bu,u_n)\in\X$. By \cref{product-e_x_1...x_n.e_y_1...y_n} we have $\ev\eu=0$ (as $u_n>u_1$) and 
	\begin{align}\label{e_ue_v=e_u+sum-e_(u_1_z_u_n)}
		\eu\ev=\sum_{\z\in\I(\tl\bu)} e_{(u_1,\z,u_n)}=\eu+\sum_{\z\in\I(\tl\bu),\ \z>\md\bu} e_{(u_1,\z,u_n)},
	\end{align}
	where the last equality is due to the fact that $\md\bu$ is the least $(n-2)$-flag belonging to $\I(\tl\bu)$. Now, by \cref{f-mapsto-f(y_..._y)-and-f-mapsto-f_D}\cref{f-mapsto-f_D-endo} and \cref{J-and-I^n/J^n},
	\begin{align*}
		0=\Phi(\ev\eu)_D=\Phi(\ev)_D\Phi(\eu)_D=\Phi(\eu)_D\Phi(\ev)_D=\Phi(\eu\ev)_D,
	\end{align*}
	which together with \cref{e_ue_v=e_u+sum-e_(u_1_z_u_n)} gives
	\begin{align}\label{Phi(e_u)_D=-sum-Phi(e_(u_1_z_u_n))}
		\Phi(\eu)_D=-\sum_{\z\in\I(\tl\bu),\ \z>\md\bu} \Phi(e_{(u_1,\z,u_n)})_D.
	\end{align}
	Observe that $(u_1,\z,u_n)>\bu$ for any $\z>\md\bu$ and $(u_1,\z,u_n)$ is not constant (as $u_n>u_1$). So, $\Phi(\eu)_D$ is a linear combination of $\Phi(\ew)_D$ for some non-constant $\w>\bu$. The result then follows by a downward induction whose base case ($\bu$ is maximal) is \cref{Phi(e_u)=0-u-maximal} and whose inductive step is \cref{Phi(e_u)_D=-sum-Phi(e_(u_1_z_u_n))}.
\end{proof}

\subsection{The action of an isomorphism on the idempotents $e_x$}

As in the classical case, the images of idempotents will play a crucial role in the description of isomorphisms. Variations of the following result are well known for classical incidence algebras~\cite{Baclawski72,Voss80,St,Kopp,Drozd-Kolesnik07,Khripchenko-Novikov09,Khr10-quasi,Kh-aut}.
\begin{lem}\label{from-Phi-to-vf}
	Assume that $n\ge 3$, $X$ and $Y$ are finite, $R$ is indecomposable and let $\Phi:\In\to I^n(Y,R)$ be an algebra isomorphism. Then there exists a bijection $\vf:X\to Y$ such that
	\begin{align}\label{Phi(e_x)_D=e_vf(x)}
		\Phi(e_x)_D=e_{\vf(x)}
	\end{align}
	for all $x\in X$.
\end{lem}
\begin{proof}
	Denote $\af(x,y)=\Phi(e_x)(y,\dots,y)$ for all $x\in X$ and $y\in Y$. By \cref{e_x-ort-idemp} and \cref{f-mapsto-f(y_..._y)-and-f-mapsto-f_D}\cref{f-mapsto-f(y_..._y)-homo} we have $\af(x,y)\in E(R)$, so $\af(x,y)\in\{0,1\}$, as $R$ is indecomposable. 
	
	Fix $y\in Y$. We claim that there is a unique $x\in X$ such that $\af(x,y)=1$. Assume that $\af(x,y)=0$ for all $x\in X$. This means that $\Phi(e_x)(y,\dots,y)=0$ for all $x\in X$, i.e. $\Phi(e_\bu)(y,\dots,y)=0$ for all constant $\bu\in\X$. By \cref{Phi(J^n)-sst-J^n} we also have $\Phi(e_\bu)(y,\dots,y)=0$ for all non-constant $\bu\in\X$. Therefore, $\Phi(e_\bu)(y,\dots,y)=0$ for all flags $\bu\in\X$, whence $\Phi(f)(y,\dots,y)=0$ for all $f\in \In$ by \cref{ex-basis}. Taking $f=\Phi\m(e_y)$, we get $e_y(y,\dots,y)=0$, a contradiction. Thus, there is $x\in X$ such that $\af(x,y)=1$. Furthermore, if there were $x'\ne x''$ with $\af(x',y)=\af(x'',y)=1$, then by \cref{e_x-ort-idemp} and \cref{f-mapsto-f(y_..._y)-and-f-mapsto-f_D}\cref{f-mapsto-f(y_..._y)-homo} we would have
	\begin{align*}
		0=\Phi(e_{x'}e_{x''})(y,\dots,y)=\Phi(e_{x'})(y,\dots,y)\Phi(e_{x''})(y,\dots,y)=\af(x',y)\af(x'',y)=1,
	\end{align*}
	a contradiction. This completes the proof of the claim.
	
	It follows that there is a well-defined map $\psi:Y\to X$ such that $\af(\psi(y),y)=1$ for all $y\in Y$. The map $\psi$ is surjective. For if not, there would be $x\in X$ such that $\af(x,y)=0$ for all $y\in Y$, i.e. $\Phi(e_x)\in J^n(Y,R)$. But then $e_x\in\Phi\m(J^n(Y,R))\sst J^n(X,R)$ by \cref{Phi(J^n)-sst-J^n}, a contradiction.
	
	Applying the same argument to $\Phi\m$ we get a surjective map $X\to Y$. Hence $|X|=|Y|$ and $\psi$ is a bijection. Define $\vf=\psi\m$. Then for any $x\in X$ there is a unique $y=\vf(x)\in Y$ such that $\af(x,\vf(x))=1$, i.e. \cref{Phi(e_x)_D=e_vf(x)} holds.
\end{proof}

\begin{cor}\label{Phi(e_x)=e_vf(x)}
	Assume that $n\ge 3$, $X$ and $Y$ are finite and $R$ is indecomposable. Let $\Phi:\In\to I^n(Y,R)$ be an algebra isomorphism and $\vf:X\to Y$ the corresponding bijection. Then $\Phi(e_x)=e_{\vf(x)}$ for all $x\in X$.
\end{cor}
\begin{proof}
	Set $\ve=\Phi(e_x)$. Then $\ve_D=e_{\vf(x)}$ by \cref{from-Phi-to-vf}, which gives \cref{rigid-idemp}\cref{ve_D-is-e_x} with $x$ replaced by $\vf(x)$. Since $e_x^2=e_x$, then applying $\Phi$, we get \cref{rigid-idemp}\cref{ve-idemp}. Finally, \cref{rigid-idemp}\cref{ve(ve.f)-and-(f.ve)ve} is obtained by applying $\Phi$ to \cref{e_x(e_x)f-and-(fe_x)e_x}. Thus, $\ve=e_{\vf(x)}$ by \cref{rigid-idemp}.
\end{proof}

\begin{rem}
	The statement of \cref{Phi(e_x)=e_vf(x)} fails for $n=2$, unless $X$ is an antichain. Under the other assumptions of \cref{Phi(e_x)=e_vf(x)}, one may show that $\Phi(e_x)$ is conjugate to $e_{\vf(x)}$ for all $x\in X$.
\end{rem}

\begin{rem}\label{vf-inv-corr-to-Phi-inv}
	Assume that $n\ge 3$, $X$ and $Y$ are finite, $R$ is indecomposable and let $\Phi:\In\to I^n(Y,R)$ be an algebra isomorphism. If $\vf:X\to Y$ is the bijection corresponding to $\Phi$, then $\vf\m:Y\to X$ is the bijection corresponding to $\Phi\m$.
	
	Indeed, if $\Phi\m(e_y)=e_{\psi(y)}$ for some bijection $\psi:Y\to X$, then $e_x=\Phi\m(\Phi(e_x))=\Phi\m(e_{\vf(x)})=e_{\psi(\vf(x))}$, whence $\psi(\vf(x))=x$ for all $x\in X$.
\end{rem}

\subsection{The action of an isomorphism on the natural basis elements $\ex$}

Let us introduce the following auxiliary $R$-submodules of $I^n(X,R)$.
\begin{defn}
	Let $1\le i\le n$ and $x\in X$. Define $V(i,x)=\Span_R\{\eu: u_i=x\}$.
\end{defn}

\begin{lem}\label{V(1_x)-right-ideal}
	The $R$-submodule $V(1,x)$ is a right ideal in $\In$.
\end{lem}
\begin{proof}
	Let $f\in V(1,x)$ and $g\in\In$. Assume that $(fg)(\bu)\ne 0$ for some $\bu\in\X$ with $u_1\ne x$. It follows from \cref{prod-in-I^n} that $f(u_1,\bv)\ne 0$ for some $\bv\in\I(\bu)$, contradicting $f\in V(1,x)$.
\end{proof}

\begin{lem}\label{Phi(V(1_x))-sst-V(1_vf(x))}
	Assume that $n\ge 3$, $X$ and $Y$ are finite and $R$ is indecomposable. Let $\Phi:\In\to I^n(Y,R)$ be an algebra isomorphism and $\vf:X\to Y$ the corresponding bijection. Then $\Phi(V(1,x))\sst V(1,\vf(x))$ for all $x\in X$.
\end{lem}
\begin{proof}
	It is enough to prove that $\Phi(\eu)\in V(1,\vf(x))$ for any generator $\eu$ of the $R$-module $V(1,x)$, i.e. for any $\bu\in\X$ such that $u_1=x$. The proof will be by induction along $<$ on the subposet of such $\bu\in\X$. So, let $\bu\in\X$ with $u_1=x$. If $\bu$ is constant, then $\eu=e_x$, so $\Phi(\eu)=e_{\vf(x)}\in V(1,\vf(x))$ by \cref{Phi(e_x)=e_vf(x)}. This is exactly the base case, because $\bu=(x,\dots,x)$ is the least flag with $u_1=x$. Let now $\bu$ be non-constant and assume that $\Phi(\ev)\in V(1,\vf(x))$ for all $\bv<\bu$ with $v_1=x$. Take $\bv=(u_1,\ii\bu)$. Obviously $v_1=u_1=x$. It is easy to see that $\bv\le\bu$ and $\bv\ne\bu$ (otherwise $\bu$ is constant), so $\bv<\bu$. Hence, by the induction hypothesis $\Phi(\ev)\in V(1,\vf(x))$. It follows from \cref{V(1_x)-right-ideal} that
	\begin{align}\label{Phi(e_ve_u)-in-V(1_vf(x))}
		\Phi(\ev\eu)=\Phi(\ev)\Phi(\eu)\in V(1,\vf(x)).
	\end{align}
	However, by \cref{product-e_x_1...x_n.e_y_1...y_n} we have 
	\begin{align}\label{e_ve_u=e_u+sum-e_(u_1_z_u_n)}
		\ev\eu=\sum_{\z\in\I(\tl\bv)} e_{(v_1,\z,u_n)}=\sum_{\z\in\I(\ii\bu)} e_{(u_1,\z,u_n)}=\eu+\sum_{\z\in\I(\ii\bu),\ \z<\md\bu} e_{(u_1,\z,u_n)},
	\end{align}
	where the last equality is due to the fact that $\md\bu$ is the greatest $(n-2)$-flag belonging to $\I(\ii\bu)$. Since $(u_1,\z,u_n)<(u_1,\md\bu,u_n)=\bu$, then by \cref{Phi(e_ve_u)-in-V(1_vf(x)),e_ve_u=e_u+sum-e_(u_1_z_u_n)} and the induction hypothesis we conclude that
	\begin{align*}
		\Phi(\eu)=\Phi(\ev\eu)-\sum_{\z\in\I(\ii\bu),\ \z<\md\bu} \Phi(e_{(u_1,\z,u_n)})\in V(1,\vf(x)).
	\end{align*}
	This proves the induction step.
\end{proof}

\begin{lem}\label{Phi-inv(V(i_y))-sst-V(i_vf-inv(y))=>Phi(V(i+1_x))-sst-V(i+1_vf(x))}
	Assume that $n\ge 3$, $X$ and $Y$ are finite and $R$ is indecomposable. Let $\Phi:\In\to I^n(Y,R)$ be an algebra isomorphism and $\vf:X\to Y$ the corresponding bijection. Fix $1\le i<n$ and suppose that $\Phi\m(V(i,y))\sst V(i,\vf\m(y))$ for all $y\in Y$. Then $\Phi(V(i+1,x))\sst V(i+1,\vf(x))$ for all $x\in X$.
\end{lem}
\begin{proof}
	Let $f\in V(i+1,x)$ and $\bu\in\Y$ with $u_{i+1}\ne\vf(x)$. Define $\bv=(\tl\bu,u_n)$. Then $v_i=u_{i+1}$, so $\ev\in V(i,u_{i+1})$. It follows that $\Phi\m(\ev)\in V(i,\vf\m(u_{i+1}))$ by the assumption on $\Phi$. By \cref{prod-in-I^n} for any $\z\in\X$ we have
	\begin{align*}
		(f\Phi\m(\ev))(\z)=\sum_{\w\in\I(\z)}f(z_1,\w)\Phi\m(\ev)(\w,z_n).
	\end{align*}
	Assume that $f(z_1,\w)\Phi\m(\ev)(\w,z_n)\ne 0$ for some $\w\in\I(\z)$. On the one hand $w_i=x$, as $f(z_1,\w)\ne 0$ and $f\in V(i+1,x)$. On the other hand $w_i=\vf\m(u_{i+1})$, as $\Phi\m(\ev)(\w,z_n)\ne 0$ and $\Phi\m(\ev)\in V(i,\vf\m(u_{i+1}))$. Hence, $x=\vf\m(u_{i+1})$, i.e. $\vf(x)=u_{i+1}$, a contradiction. Thus, $f\Phi\m(\ev)=0$, i.e. $\Phi(f)\ev=0$. Since $v_n=u_n$ and $\ii\bv=\tl\bu\in\I(\bu)$, by \cref{(fe_y)(z)=f(z_1_v)} we have
	\begin{align*}
		(\Phi(f)\ev)(\bu)=\Phi(f)(u_1,\ii\bv)=\Phi(f)(u_1,\tl\bu)=\Phi(f)(\bu).
	\end{align*}
	Consequently, $\Phi(f)(\bu)=0$, showing that $\Phi(f)\in V(i+1,\vf(x))$.
\end{proof}

\begin{lem}\label{Phi(e_u)(e_v)-ne-0=>v_i=vf(u_i)}
	Assume that $n\ge 3$, $X$ and $Y$ are finite and $R$ is indecomposable. Let $\Phi:\In\to I^n(Y,R)$ be an algebra isomorphism and $\vf:X\to Y$ the corresponding bijection. For all $\bu\in\X$ and $\bv\in\Y$, if $\Phi(\eu)(\bv)\ne 0$, then $v_i=\vf(u_i)$ for all $1\le i\le n$.
\end{lem}
\begin{proof}
	By induction on $i$ we are going to prove that for all $x\in X$ and $y\in Y$:
	\begin{align}\label{Phi(V(i_x))-sst-V(i_vf(x))-and-analog-for-Phi-inv}
		\Phi(V(i,x))\sst V(i,\vf(x))\quad\text{and}\quad\Phi\m(V(i,y))\sst V(i,\vf\m(y)).
	\end{align}
	The base case is \cref{Phi(V(1_x))-sst-V(1_vf(x))} applied to the pairs $(\Phi,\vf)$ and $(\Phi\m,\vf\m)$. For the induction step assume \cref{Phi(V(i_x))-sst-V(i_vf(x))-and-analog-for-Phi-inv} for some $1\le i<n$. Then $\Phi(V(i+1,x))\sst V(i+1,\vf(x))$ for all $x\in X$ by \cref{Phi-inv(V(i_y))-sst-V(i_vf-inv(y))=>Phi(V(i+1_x))-sst-V(i+1_vf(x))} applied to $(\Phi,\vf)$, and $\Phi\m(V(i+1,y))\sst V(i+1,\vf\m(y))$ for all $y\in Y$ by \cref{Phi-inv(V(i_y))-sst-V(i_vf-inv(y))=>Phi(V(i+1_x))-sst-V(i+1_vf(x))} applied to $(\Phi\m,\vf\m)$ (see \cref{vf-inv-corr-to-Phi-inv}). Thus, \cref{Phi(V(i_x))-sst-V(i_vf(x))-and-analog-for-Phi-inv} holds for all $1\le i\le n$. 
	
	In particular, since $\eu\in\bigcap_{i=1}^n V(i,u_i)$, then $\Phi(\eu)\in\bigcap_{i=1}^n V(i,\vf(u_i))$, so that $\Phi(\eu)(\bv)\ne 0$ implies $v_i=\vf(u_i)$ for all $1\le i\le n$.
\end{proof}

\begin{cor}\label{vf-order-iso}
	Assume that $n\ge 3$, $X$ and $Y$ are finite and $R$ is indecomposable. Let $\Phi:\In\to I^n(Y,R)$ be an algebra isomorphism and $\vf:X\to Y$ the corresponding bijection. Then $\vf$ is an order isomorphism.
\end{cor}
\begin{proof}
	Given $x\le y$ in $X$, set $\bu=(x,y,\dots,y)\in\X$. Then $\Phi(\eu)\ne 0$, so there exists $\bv\in\Y$ such that $\Phi(\eu)(\bv)\ne 0$. By \cref{Phi(e_u)(e_v)-ne-0=>v_i=vf(u_i)} we have $v_1=\vf(x)$ and $v_2=\vf(y)$, so $\vf(x)\le\vf(y)$, as $\bv\in\Y$. Hence, $\vf$ is order-preserving. The same argument applied to the pair $(\Phi\m,\vf\m)$ shows that $\vf\m$ is also order-preserving. Thus, $\vf$ is an order isomorphism.
\end{proof}

\begin{cor}\label{Phi(ex)-in-Span(e_vf(x))}
	Assume that $n\ge 3$, $X$ and $Y$ are finite and $R$ is indecomposable. Let $\Phi:\In\to I^n(Y,R)$ be an algebra isomorphism and $\vf:X\to Y$ the corresponding order isomorphism. Then $\Phi(\ex)\in\Span_R\{e_{\vf(\x)}\}$ for all $\x\in\X$.
\end{cor}
\begin{proof}
	This follows from \cref{Phi(e_u)(e_v)-ne-0=>v_i=vf(u_i),vf-order-iso}.
\end{proof}

In view of \cref{Phi(ex)-in-Span(e_vf(x))} we can define maps $c:\X\to R$ and $c':\Y\to R$ such that
\begin{align}\label{Phi(e_u)=c(u)e_u-and-Phi-inv(e_v)=c'(v)e_vf-inv(v)}
	\Phi(\ex)=c(\x)e_{\vf(\x)},\ \forall\x\in\X,\quad\text{and}\quad \Phi\m(\ey)=c'(\y)e_{\vf\m(\y)},\ \forall\y\in\Y.
\end{align}

\begin{lem}\label{c(u)-is-1}
	Assume that $n\ge 3$, $X$ and $Y$ are finite and $R$ is indecomposable. Let $\Phi:\In\to I^n(Y,R)$ be an algebra isomorphism, $\vf:X\to Y$ the corresponding order isomorphism and $c:\X\to R$ given by \cref{Phi(e_u)=c(u)e_u-and-Phi-inv(e_v)=c'(v)e_vf-inv(v)}. Then $c(\x)=1$ for all $\x\in\X$.
\end{lem}
\begin{proof}
We first prove that $c(\x)\in R^*$ for all $\x\in\X$. Indeed, by \cref{Phi(e_u)=c(u)e_u-and-Phi-inv(e_v)=c'(v)e_vf-inv(v)} we have
\begin{align*}
	1=e_{\vf(\x)}(\vf(\x))=\Phi(\Phi\m(e_{\vf(\x)}))(\vf(\x))=c'(\vf(\x))\Phi(\ex)(\vf(\x))=c'(\vf(\x))c(\x),
\end{align*}
so $c(\x)\in R^*$.

Now, let $\bu,\bv\in\X$ with $\tl\bu=\ii\bv$. Then by \cref{product-e_x_1...x_n.e_y_1...y_n,Phi(e_u)=c(u)e_u-and-Phi-inv(e_v)=c'(v)e_vf-inv(v)} we have
\begin{align*}
	&c(\bu)c(\bv)\sum_{\w\in\I(\tl\bu)} e_{(\vf(u_1),\vf(\w),\vf(v_n))}=c(\bu)c(\bv)e_{\vf(\bu)} e_{\vf(\bv)}=\Phi(\eu)\Phi(\ev)=\Phi(\eu\ev)\\
	&\quad=\sum_{\w\in\I(\tl\bu)} \Phi\left(e_{(u_1,\w,v_n)}\right)=\sum_{\w\in\I(\tl\bu)} c(u_1,\w,v_n)e_{(\vf(u_1),\vf(\w),\vf(v_n))}.
\end{align*}
Hence, 
\begin{align}\label{c(u_1_w_v_n)=c(u)c(v)}
	c(u_1,\w,v_n)=c(\bu)c(\bv),\quad\text{if }\tl\bu=\ii\bv\text{ and }\w\in\I(\tl\bu).
\end{align}
In particular, taking $\bv=(\tl\bu,u_n)$ and $\w=\md\bu$ in \cref{c(u_1_w_v_n)=c(u)c(v)} we have
\begin{align*}
	c(\bu)=c(u_1,\md\bu,u_n)=c(u_1,\w,v_n)=c(\bu)c(\bv)=c(\bu)c(\tl\bu,u_n).
\end{align*}
Since $c(\bu)\in R^*$, we deduce that
\begin{align}\label{c(t(u)_u_n)=1}
	c(\tl\bu,u_n)=1\quad\text{for all }\bu\in\X.
\end{align}
Similarly one shows that $c(\bv)=c(v_1,\ii\bv)c(\bv)$, whence
\begin{align}\label{c(v_1_i(v))=1}
	c(v_1,\ii\bv)=1\quad\text{for all }\bv\in\X.
\end{align}

Finally, given $\x\in\X$, set $\bu=(x_1,\ii{\ii\x},x_n)$, $\bv=(\ii{\ii\x},x_n,x_n)$ and $\w=\md\x$. Then $\tl\bu=\ii\bv$ and 
\begin{align*}
	\w=(x_2,\dots,x_{n-1})\in[x_1,x_2]\times\dots\times[x_{n-3},x_{n-2}]\times[x_{n-2},x_n]=\I(\tl\bu).
\end{align*}
Since, moreover, $\bu=(v_1,\ii\bv)$ and $\bv=(\tl\bu,u_n)$, by \cref{c(u_1_w_v_n)=c(u)c(v),c(t(u)_u_n)=1,c(v_1_i(v))=1} we have
\begin{align*}
	c(\x)=c(x_1,\md\x,x_n)=c(\bu)c(\bv)=c(v_1,\ii\bv)c(\tl\bu,u_n)=1.
\end{align*}
\end{proof}

\begin{thrm}\label{iso-I^n(X_R)->I^n(Y_R)}
	Assume that $n\ge 3$, $X$ and $Y$ are finite and $R$ is indecomposable. For any algebra isomorphism $\Phi:\In\to I^n(Y,R)$ there exists a unique order isomorphism $\vf:X\to Y$ such that $\Phi=\Phi_\vf$.
\end{thrm}
\begin{proof}
	By \cref{Phi(e_u)=c(u)e_u-and-Phi-inv(e_v)=c'(v)e_vf-inv(v),c(u)-is-1} we have $\Phi(\ex)=e_{\vf(\x)}=\Phi_{\vf}(\ex)$ for all $\x\in\X$. Hence, $\Phi(f)=\Phi_\vf(f)$ for all $f\in\In$ by \cref{ex-basis}. For the uniqueness assume that $\Phi_\vf=\Phi_\psi$ for some order isomorphisms $\vf,\psi:X\to Y$. Then $e_{\vf(x)}=\Phi_\vf(e_x)=\Phi_\psi(e_x)=e_{\psi(x)}$ for all $x\in X$, whence $\vf=\psi$.
\end{proof}

As a consequence, we obtain an analogue of the isomorphism theorem for classical incidence algebras~\cite{Voss80,Froelich85,Parmenter-Schmerl-Spiegel90,Khripchenko-Novikov09,Khr10-quasi}.

\begin{cor}[The isomorphism theorem for $n$-th partial flag incidence algebras]\label{iso-thrm}
	Let $n \ge 3$, $X$ and $Y$ be finite and $R$ be indecomposable. Then 
	$$
	\In\cong\In[Y]\impl X\cong Y.
	$$
\end{cor}

\begin{cor}\label{Aut(I^n(X_R))}
	Let $n \ge 3$, $X$ be finite and $R$ be indecomposable. Then 
	$$
	\Aut(\In)\cong\Aut(X).
	$$
\end{cor}
\begin{proof}
	By \cref{iso-I^n(X_R)->I^n(Y_R)} there is a bijection $\Aut(\In)\to\Aut(X)$ sending $\Phi\in\Aut(\In)$ to the corresponding $\vf\in\Aut(X)$. It is a group homomorphism,
	because $\Phi_{\vf\circ\psi}(\ex)=e_{(\vf\circ\psi)(\x)}=(\Phi_\vf\circ\Phi_\psi)(\ex)$ for all $\x\in\X$.
\end{proof}

\section*{Acknowledgements}

The main results were obtained with the assistance of Aristotle (Harmonic). The AI-generated arguments were revised and completely rewritten by the author in a human language. ChatGPT (OpenAI), Claude (Anthropic) and Gemini (Google) were then used to write a draft of the introduction and to revise the final version of the paper.

	\bibliography{bibl}{}
	\bibliographystyle{acm}

\end{document}